%% file: main.tex
\documentclass[11pt,a4paper]{article}

\usepackage[hmargin=22mm,vmargin=20mm]{geometry}
\usepackage[T1]{fontenc}
\usepackage{lmodern,amsmath,amssymb,amsthm,microtype,booktabs,tikz}
\usepackage[colorlinks=true,allcolors=black]{hyperref}

\hypersetup{
  pdfauthor={Alexander Tolmachev},
  pdftitle={A counterexample to the Heppes--Lenz conjecture on coverings of the plane}
}

\newtheorem{theorem}{Theorem}
\newcommand{\area}{\operatorname{area}}
\newcommand{\doi}[1]{\href{https://doi.org/#1}{doi:#1}}

\input{figures.tex}

\title{\vspace{-1.35em}A counterexample to the Heppes--Lenz conjecture\\
       on coverings of the plane}
\author{Alexander Tolmachev\thanks{Moscow Institute of Physics and Technology.
  E-mail \href{mailto:tolmachev.ad@phystech.edu}{tolmachev.ad@phystech.edu}}}
\date{\vspace{-2.35em}}

\begin{document}

\maketitle

\begin{abstract}
We disprove the planar Heppes--Lenz conjecture, posed by Heppes in 1998
following work of Lenz in 1956. It asserts that disks minimize the number
of convex bodies of diameter at most one needed per unit area to cover the
plane. We construct a periodic tiling by convex pentagons, hexagons and
heptagons of diameter one. The mean tile area is $13/20$, which exceeds
the area $3\sqrt{3}/8$ of a regular hexagon of diameter one.
A second realization raises the mean area above $0.6583502$.
Consequently, for all sufficiently large $k$, every planar set of diameter
one can be partitioned into at most $k$ parts of diameter less than
$1.092236/\sqrt{k}$. This disproves Filimonov's 2010 conjecture that the
optimal leading constant is $\sqrt{2\pi/(3\sqrt{3})}$.

\smallskip\noindent
\textbf{Keywords.} Plane coverings, periodic tilings, diameter partitions.

\smallskip\noindent
\textbf{Mathematics Subject Classification (2020).} 52C15, 52C20.
\end{abstract}

\section{Introduction}

How many disks of diameter one are needed per unit area to cover the plane?
The regular hexagonal tiling of side $1/2$ gives a covering by
$8/(3\sqrt3)$ circumscribed disks per unit area.
Kershner~\cite{kershner} proved in 1939 that this is optimal.

Can convex bodies of diameter at most one do better? For a covering
$\mathcal C$ by such bodies and the closed disk $B_R$ of radius $R$
about the origin, put
\[
  \rho(\mathcal C)=\liminf_{R\to\infty}
  \frac{\#\{C\in\mathcal C:C\subseteq B_R\}}{\pi R^2}.
\]
In any covering by disks of diameter one, those contained in $B_R$ cover
$B_{R-1}$. Rescaling $B_{R-1}$ to $B_1$ and applying Kershner's theorem
gives the stated lower bound.

In 1956 Lenz~\cite{lenz,zerlegung} used regular hexagons to bound the
diameters of the parts in a partition of a planar set of diameter one.
Heppes~\cite{heppes} posed the related covering problem in 1998.
In 2005 Brass, Moser and Pach~\cite[\S1.3, Conjecture~4]{bmp} attributed
to Heppes and Lenz the conjecture that in every dimension a thinnest
covering by balls of diameter one minimizes the number of convex bodies
of diameter at most one per unit volume.

In 2010 Filimonov~\cite{codes} conjectured that Lenz's partition bound is
asymptotically exact. In 2014 he extended his conjecture to dimensions
up to five~\cite[\S5.3]{fil14}. In 2021 Cohn and Salmon~\cite[Remark~3.5]{cs}
noted that the covering problem was open even in the plane.

Lenz also asked for the largest mean tile area in a tiling of the plane
by sets of diameter at most one. Brass, Moser and Pach~\cite[\S11.1, Problem~9]{bmp}
observe that improving on regular hexagons requires changing the
combinatorial structure of the tiling. Our second tiling combines
pentagons, hexagons and heptagons to raise the mean area from
$3\sqrt3/8=0.649519\ldots$ to more than $0.6583502$.
This disproves both conjectures in the plane.

\begin{theorem}\label{thm}
There are periodic tilings $\mathcal T_1,\mathcal T_2$ of the plane by
convex pentagons, hexagons and heptagons of diameter one such that
\[
  \rho(\mathcal T_1)=\frac{20}{13}<\frac{8}{3\sqrt3}
  \qquad\text{and}\qquad
  \rho(\mathcal T_2)<1.5189485.
\]
\end{theorem}

Modulo the chosen periods there are four tiles of each kind.
In $\mathcal T_1$ the heptagon's gain over a regular hexagon outweighs
the other two losses combined. In $\mathcal T_2$ even the pentagon gains area.

\clearpage

\begin{figure}[t]
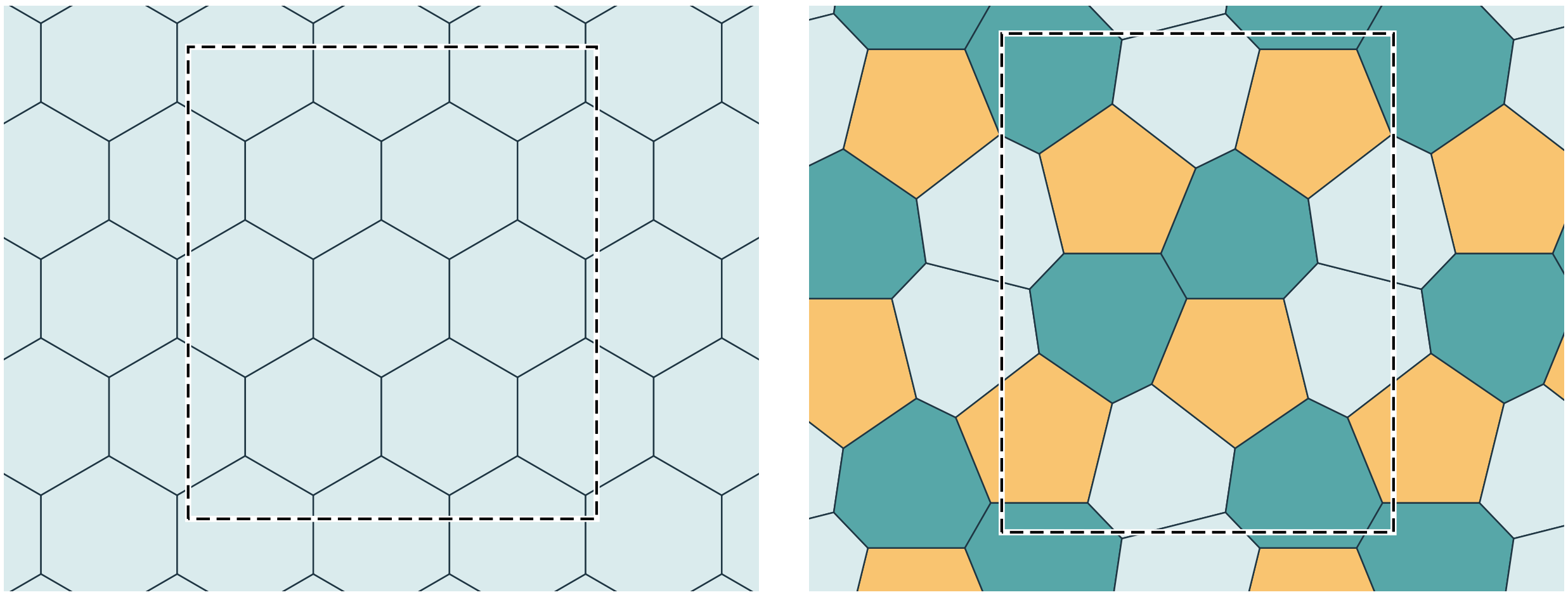

\centering
\comparison
\caption{The regular hexagonal tiling and $\mathcal T_2$ at the same scale.
  Each dashed rectangle represents twelve tiles modulo translations.}
\label{fig:tilings}
\end{figure}

\section{The construction}\label{sec:construction}

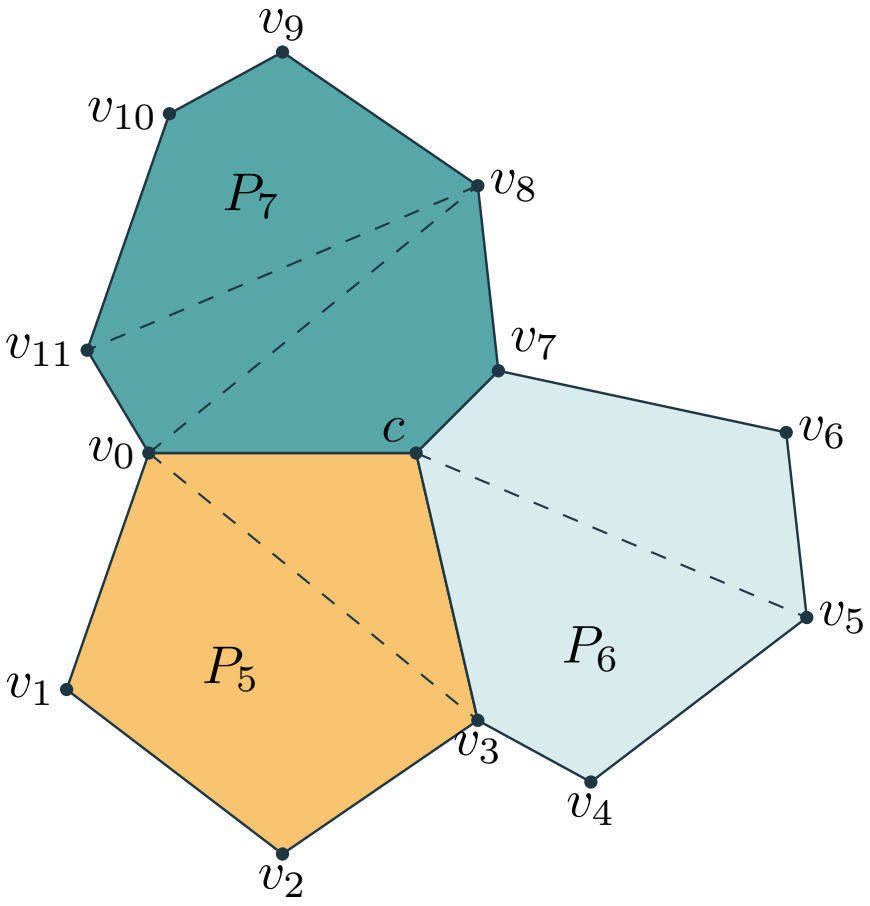
\begin{figure}[!ht]
\centering
\begin{minipage}{0.415\linewidth}
\centering
\patchdiagram
\end{minipage}\hfill
\begin{minipage}{0.58\linewidth}
\centering
\renewcommand{\arraystretch}{1.17}
\begin{tabular}{@{}crr@{}}
\toprule
        & \multicolumn{1}{c}{I} & \multicolumn{1}{c}{II}\\
\midrule
$(A,B)$ &  $(51,65)$ &  $(790809,1005854)$ \\
$(a,b)$ &  $(-6,10)$ &  $(-104099,181465)$ \\
$p$     & $(-8,-23)$ & $(-141126,-344845)$ \\
$q$     & $(13,-39)$ &  $(195813,-603656)$ \\
$s$     & $(32,-26)$ &  $(490897,-402198)$ \\
$t$     &   $(34,8)$ &   $(529389,143571)$ \\
$c$     &   $(26,0)$ &        $(391626,0)$ \\
$M$     &     $1700$ &      $402743297305$ \\
\bottomrule
\end{tabular}
\end{minipage}
\caption{The three polygons in example~I and the data for both examples.
  The dashed segments have length $\sqrt M$ before scaling. In particular,
  $v_8v_0$ and $v_8v_{11}$ are distinct diameters of $P_7$. No disk of the
  same diameter can contain $P_7$, since $v_8$ would have two antipodes.}
\label{fig:patch}
\end{figure}

Both tilings are generated by a patch of three polygons meeting at a point $c$
(Figures~\ref{fig:tilings} and~\ref{fig:patch}).
We give coordinates before scaling. Write $O=(0,0)$ and take the period
vectors $U=(2A,0)$ and $V=(0,2B)$. Define a half-turn $f$ and two glide
reflections $g,h$ by
\[
  f(x,y)=(a-x,b-y),\qquad
  g(x,y)=(A+a-x,B+y),\qquad
  h(x,y)=(A+x,b-B-y).
\]
Write $f'(z)=f(z)+U$. Starting from the points $p,q,s,t$ in
Figure~\ref{fig:patch}, set
\[
  (v_0,\ldots,v_{11})=(O,p,q,s,h(p),h(q),f'(t),t,g(q),g(s),f(p),f(O)).
\]
Our three polygons, with vertices listed in counterclockwise order, are
\[
  \begin{aligned}
    P_5 &= (v_0,v_1,v_2,v_3,c), \\
    P_6 &= (c,v_3,v_4,v_5,v_6,v_7), \\
    P_7 &= (v_7,v_8,v_9,v_{10},v_{11},v_0,c).
  \end{aligned}
\]
Take these three polygons and their images under $f,g,h$. Translate
the resulting twelve polygons by all integer combinations of $U,V$.
Finally, scale the plane by $1/\sqrt M$.

\clearpage
\section{Proof of Theorem~\ref{thm}}

\paragraph{Convexity and diameter.}
For each polygon take the minimum $\Delta$ of $\det(v-u,z-u)$ over its
directed edges $uv$ and its vertices $z\ne u,v$. Direct substitution
gives Table~\ref{tab:checks}. For instance, the minimum for $P_5$ in
example~I is $\det(v_3-v_2,c-v_2)=19\cdot39-13\cdot13=572$.
\begin{table}[!ht]
\centering
\begin{tabular}{@{}ccrrlr@{}}
\toprule
   &  Tile &     $\Delta$ &      Maximum & Pairs at maximum     & Next largest \\
\midrule
I  & $P_5$ &          572 &         1700 & $(0,3)$              &         1690 \\
   & $P_6$ &          250 &         1700 & $(c,5)$              &         1684 \\
   & $P_7$ &          160 &         1700 & $(0,8),(8,11)$       &         1690 \\
\midrule
II & $P_5$ & 135050267970 & 402743297305 & $(0,2),(2,c)$        & 402743095813 \\
   & $P_6$ &  56185196862 & 402743297305 & $(c,5)$              & 402742984753 \\
   & $P_7$ &  41155566333 & 402743297305 & $(8,11),(0,9),(9,c)$ & 402743095813 \\
\bottomrule
\end{tabular}
\caption{The two largest distinct squared distances before scaling.
  Pairs use $i$ for $v_i$.}
\label{tab:checks}
\end{table}

Since $\Delta>0$, all other vertices lie to the left of each directed edge.
The polygons are therefore convex and positively oriented. Convexity of
distance in each argument shows that the diameter is attained at vertices,
so it is exactly $\sqrt M$ for every tile before scaling.

\paragraph{Edge pairings.}
Work in the original coordinates and orient all tile boundaries
counterclockwise. The three edges from $c$ to $v_0,v_3,v_7$ occur twice
in opposite directions within the patch. Write $e_i=(v_i,v_{i+1})$
with indices modulo $12$, and let $\bar e$ denote the reverse of $e$.
The remaining edges satisfy
\[
  \begin{aligned}
    f(e_0) &= \bar e_{10}, & f(e_{11}) &= \bar e_{11}, &
    f'(e_5) &= \bar e_7,   & f'(e_6)   &= \bar e_6, \\
    h(e_1) &= e_4,         & g(e_2)    &= e_8,        & g(e_3) &= e_9.
  \end{aligned}
\]
For instance, $g(v_3)=v_9$ and $g(v_4)=g(h(p))=f(p)=v_{10}$.
In the second line $g,h$ reverse orientation, so the edges again cancel
when the image boundaries are read counterclockwise.

The linear parts of $g,h$ preserve the period lattice.
Since $g^2,h^2$ translate by $V,U$, respectively, and $gh=f$,
$hg=f+U-V$, the group modulo period translations consists of $1,f,g,h$.
Thus the pairings hold on every copy, with $e_{11}$ and $e_6$ each
paired to its half-turn image on another copy.

\paragraph{Multiplicity.}
The number of tiles containing a point is constant off the edges. Indeed, join
two points off the edges by a polygonal path crossing edges transversely,
avoiding vertices and intersections of noncollinear edges. The path meets
only finitely many polygons, and the changes at each crossing cancel by
the pairings.

This constant $m$ is a positive integer since the polygons have interior.
Integrating over a period rectangle shows that the twelve areas sum to
$4ABm$. Every polygon fits in a square of side
$\sqrt M$, whence $m\le 3M/(AB)<2$. Thus $m=1$. By local finiteness the
union of the closed tiles is closed, so they cover the plane with disjoint
interiors.

\paragraph{Counting tiles.}
After scaling, each half-open period rectangle of area $4AB/M$
contains twelve tile centroids. Only $O(R)$ rectangles come within distance
one of $\partial B_R$, so $B_R$ contains $3M\pi R^2/(AB)+O(R)$ whole tiles.
Consequently
\[
  \frac{1}{\rho(\mathcal T_1)}=\frac{51\cdot65}{3\cdot1700}
  =\frac{13}{20}>\frac{3\sqrt3}{8},\qquad
  \frac{1}{\rho(\mathcal T_2)}=\frac{265146131962}{402743297305}
  =0.658350204\ldots .
\]
The first comparison reduces to $26^2>25\cdot27$.
The second gives $\rho(\mathcal T_2)<1.5189485$.\hfill$\square$

\clearpage
\section{Partitions into sets of smaller diameter}\label{sec:partitions}

Let $d_{2,k}$ be the infimum of all $d$ such that every planar set of
diameter one admits a partition into at most $k$ parts of diameter at most
$d$. Define $b_k$ similarly for the disk $B_{1/2}$ alone.
As Filimonov~\cite[\S5.3]{fil14} observed, $\sqrt{k}\,b_k$ and
$\sqrt{k}\,d_{2,k}$ have a common limit $\Phi_2$. We include a proof.

Consider a periodic covering by compact sets of diameter at most one,
with $q$ sets $Q_1,\ldots,Q_q$ per period, counted with multiplicity.
Write $qS$ for the area of a period cell.
Dilate by $r>0$ and translate uniformly modulo the new periods.
For a compact set $X$ of diameter one, $y+rQ_i$ meets $X$ exactly when
$y\in X-rQ_i=\{x-rz:x\in X,\ z\in Q_i\}$. Summing over lattice translates
and applying the isodiametric inequality to $X-rQ_i$, of diameter at most
$1+r$, we find that the expected number of sets meeting $X$ is
\[
  \frac{1}{qSr^2}\sum_{i=1}^{q}\area(X-rQ_i)
  \le \frac{\pi(1+r)^2}{4Sr^2}.
\]
Put $\gamma=\sqrt{\pi/(4S)}$. For $\sqrt{k+1}>\gamma$ and
$r>\gamma/(\sqrt{k+1}-\gamma)$ the expectation is less than $k+1$.
Some translate thus covers $X$ with at most $k$ sets. Applying this
to the closure of any given set and assigning overlaps arbitrarily yields
$d_{2,k}\le\gamma/(\sqrt{k+1}-\gamma)$, so
$L:=\limsup_{n\to\infty}\sqrt{n}\,d_{2,n}\le\gamma$.

Conversely, cover $B_{1/2}$ by at most $k$ compact sets of diameter at most
$d=b_k+1/k$, taking closures of the parts. Put $s=\sqrt d$.
Since $b_k\le d_{2,k}=O(k^{-1/2})$, we have $s\to0$.
For large $k$, choose the centre of an axis-parallel square of side $s$
uniformly in $B_{1/2-s/\sqrt2}$.
The square lies in $B_{1/2}$. For each set the centres giving an
intersection lie in a square of side $s+d$. Thus some square meets
$m\le k(s+d)^2/[\pi(1/2-s/\sqrt2)^2]$ sets.
Repeat these sets with periods $(s,0),(0,s)$ and dilate by $1/d$.
For each fixed $k$ this yields a periodic covering with $S=s^2/(md^2)$.
Hence $L\le\sqrt{\pi/(4S)}\le\sqrt{k}\,d(1+s)/(1-\sqrt{2}\,s)$.
Taking the lower limit as $k\to\infty$ gives
$L\le\liminf_{k\to\infty}\sqrt{k}\,b_k$.
Since $b_k\le d_{2,k}$, the assertion follows.

The isodiametric inequality gives $kb_k^2\ge1$, so $\Phi_2\ge1$.
Thus $d_{2,k}\sim\Phi_2/\sqrt{k}$. For $\mathcal T_2$ we obtain
\[
  \Phi_2=\lim_{k\to\infty}\sqrt{k}\,d_{2,k}
  \le \sqrt{\frac{402743297305\pi}{4\cdot265146131962}}
  <1.092236<\sqrt{\frac{2\pi}{3\sqrt3}}=1.099636110\ldots\,.
\]
The last constant is Lenz's upper bound~\cite[(1.2)]{fil}, which
Filimonov~\cite{codes,fil14} conjectured to be exact.
The exact value of $\Phi_2$ remains open.

\medskip\noindent
\textbf{AI usage.} OpenAI's ChatGPT-6.3 Astra assisted the author in finding the tilings, developing the proofs, verifying the calculations, and editing the manuscript.

\end{document}

%% file: figures.tex
\definecolor{pent}{RGB}{249,196,112}
\definecolor{hexa}{RGB}{218,235,237}
\definecolor{hept}{RGB}{87,167,168}
\definecolor{edge}{RGB}{31,54,67}

\tikzset{
  tile/.style={draw=edge,fill=#1,line width=0.46pt,line join=round},
  period/.style={draw=black,line width=0.8pt,dash pattern=on 4pt off 2pt,
    preaction={draw=white,solid,line width=1.8pt}}
}

\newcommand{\mixedpatch}{%
  \path[tile=pent] (0,0)--(-0.222379,-0.543388)--(0.308551,-0.951208)
    --(0.773528,-0.633761)--(0.617103,0)--cycle;
  \path[tile=hexa] (0.617103,0)--(0.773528,-0.633761)--(1.023735,-0.755639)
    --(1.554664,-0.347819)--(1.494011,0.059711)--(0.834182,0.226231)--cycle;
  \path[tile=hept] (0.834182,0.226231)--(0.773528,0.633761)--(0.308551,0.951208)
    --(0.058345,0.829330)--(-0.164033,0.285943)--(0,0)--(0.617103,0)--cycle;
}

\newcommand{\comparison}{%
  \begin{tikzpicture}[x=1.64cm,y=1.64cm]
    \begin{scope}
      \clip (-2.4,-1.86) rectangle (2.4,1.86);
      \foreach \i in {-4,...,4} {
        \foreach \j in {-3,...,3} {
          \begin{scope}[shift={({0.8660254*(\i+0.5*mod(abs(\j),2))},{0.75*\j})}]
            \path[tile=hexa] (30:0.5)--(90:0.5)--(150:0.5)--(210:0.5)
                --(270:0.5)--(330:0.5)--cycle;
          \end{scope}
        }
      }
      \draw[period] (-1.229038,-1.4) rectangle (1.369038,1.6);
    \end{scope}
    \begin{scope}[xshift=8.40cm]
      \clip (-2.4,-1.86) rectangle (2.4,1.86);
      \foreach \i in {-2,-1,0,1,2} {
        \foreach \j in {-1,0,1} {
          \begin{scope}[shift={({2.492226*\i},{3.169938*\j})}]
            \mixedpatch
            \begin{scope}[shift={(-0.164033,0.285943)},xscale=-1,yscale=-1]
              \mixedpatch
            \end{scope}
            \begin{scope}[shift={(1.082080,1.584969)},xscale=-1]
              \mixedpatch
            \end{scope}
            \begin{scope}[shift={(1.246113,-1.299027)},yscale=-1]
              \mixedpatch
            \end{scope}
          \end{scope}
        }
      }
      \draw[period] (-1.176113,-1.484969) rectangle (1.316113,1.684969);
    \end{scope}
  \end{tikzpicture}%
}

\newcommand{\patchdiagram}{%
  \begin{tikzpicture}[
    x=0.068cm,y=0.068cm,
    every node/.style={font=\small,inner sep=2pt}
  ]
    \foreach \i/\x/\y in {0/0/0,1/-8/-23,2/13/-39,3/32/-26,4/43/-32,
      5/64/-16,6/62/2,7/34/8,8/32/26,9/13/39,10/2/33,11/-6/10,12/26/0}
      \coordinate (v\i) at (\x,\y);
    \path[tile=pent] (v0)--(v1)--(v2)--(v3)--(v12)--cycle;
    \path[tile=hexa] (v12)--(v3)--(v4)--(v5)--(v6)--(v7)--cycle;
    \path[tile=hept] (v7)--(v8)--(v9)--(v10)--(v11)--(v0)--(v12)--cycle;
    \draw[edge,dashed] (v0)--(v3) (v12)--(v5) (v0)--(v8) (v8)--(v11);
    \foreach \i/\a in {0/left,1/left,2/below,3/below,4/below,
      5/right,6/right,7/above right,8/right,9/above,10/left,11/left}
      \fill[edge] (v\i) circle[radius=1.25pt] node[\a,black] {$v_{\i}$};
    \fill[edge] (v12) circle[radius=1.25pt] node[above left,black] {$c$};
    \node at (8,-21) {$P_5$};
    \node at (43,-19) {$P_6$};
    \node at (10,25) {$P_7$};
  \end{tikzpicture}%
}